\documentclass[11pt,reqno]{amsart}
\usepackage[letterpaper, total={6in, 8in}, left=1.25in, top=1.5in]{geometry}

\usepackage{amsmath}
\usepackage{amsfonts}
\usepackage{amssymb}
\usepackage{graphicx}
\usepackage{color}
\usepackage{hyperref}
\numberwithin{equation}{section}
\newtheorem{theorem}{Theorem}[section]
\newtheorem{proposition}[theorem]{Proposition}
\newtheorem{lemma}[theorem]{Lemma}
\newtheorem{corollary}[theorem]{Corollary}

\theoremstyle{remark}
\newtheorem{remark}[theorem]{Remark}

\newcommand{\R}{\mathbb R}
\newcommand{\Om}{\Omega}
\newcommand{\dd}{\, d}
\newcommand{\ds}{\,d\sigma}
\newcommand{\eps}{\varepsilon}
\newcommand{\fsh}{f^\sharp}
\newcommand{\ush}{v_{f^\sharp}}
\newcommand{\ws}{w^\sharp}
\DeclareMathOperator{\dist}{dist}
\DeclareMathOperator{\tr}{tr}

\begin{document}
\title[Talenti comparison for the Robin problem]
{Talenti comparison for the Robin problem in high dimensions}

\author{Weixuan Tang}
\address{Weixuan Tang, School of Mathematical Sciences, Fudan University,
200433, Shanghai, China}
\email{24110180046@m.fudan.edu.cn}
\author{Kui Wang}
\address{Kui Wang, School of Mathematical Sciences, Soochow University,
215006, Suzhou, China}
\email{kuiwang@suda.edu.cn}

\subjclass[2020]{35J25, 35B51, 35J05}
\keywords{Talenti comparison, Robin boundary conditions, Schwarz rearrangement,
 Brunn--Minkowski inequality}

\begin{abstract}
We study Talenti-type comparison for the Robin problem on bounded open sets with Lipschitz boundary in $\R^N$. For every positive Robin parameter, we prove that the decreasing Schwarz rearrangement of the Robin torsion function is bounded above by the corresponding torsion function on the ball of the same volume. The proof relies on a supremal convolution adapted to the Robin boundary condition and a sharp volume estimate for its positivity set. As a consequence, we establish an $L^1$ comparison for general nonnegative data. These results answer in the affirmative two open questions posed by Alvino, Nitsch, and Trombetti \cite{ANT23}.

\end{abstract}

\maketitle

\section{Introduction}\label{sect1}

Let $\Om$ be a nonempty bounded open subset of $\R^N$, $N\geq 2$, with Lipschitz boundary, and let $B_R$ be the ball centered at the origin with $|B_R|=|\Om|$. For a nonnegative function $f\in L^2(\Om)$, we denote by $f^\sharp$ its decreasing Schwarz rearrangement on $B_R$. Let $u_D$ and $v_D$ solve
\[
-\Delta u_D=f\quad\text{in }\Om,\qquad
-\Delta v_D=f^\sharp\quad\text{in }B_R
\]
with zero Dirichlet boundary conditions. In his classical paper \cite{Tal76}, Talenti established the pointwise comparison
\[
u_D^\sharp(x)\leq v_D(x)\quad\text{for a.e. }x\in B_R.
\]
The proof relies on the isoperimetric inequality applied to the superlevel sets of the solution. For the Robin problem, part of the boundary of a superlevel set may lie on $\partial\Om$, giving rise to an additional term involving the boundary values of the solution.

In this paper, we consider the Poisson equation with the Robin boundary condition
\begin{equation}\label{1.1}
\begin{cases}
-\Delta u=f &\text{in }\Om,\\
\partial_\nu u+\beta u=0 &\text{on }\partial\Om,
\end{cases}
\end{equation}
where $\nu$ is the outer unit normal and $\beta>0$. All solutions are understood in the weak sense. We write $u_f$ for the solution of \eqref{1.1} and $v_{f^\sharp}$ for the solution of the corresponding problem on $B_R$ with right-hand side $f^\sharp$ and the same Robin parameter.

For $f\equiv 1$, we write $w=u_1$ and $W=v_1$. Thus $w$ is the Robin torsion function of $\Om$ and satisfies
\begin{equation}\label{1.2}
\begin{cases}
-\Delta w=1 &\text{in }\Om,\\
\partial_\nu w+\beta w=0 &\text{on }\partial\Om.
\end{cases}
\end{equation}
Set $V=|\Om|$, $\omega_N=|B_1|$, and $R=(V/\omega_N)^{1/N}$. On $B_R$, the solution of \eqref{1.2} is explicitly given by
\begin{equation}\label{1.3}
W(x)=\frac{R^2-|x|^2}{2N}+\frac{R}{N\beta}.
\end{equation}
Bucur and Giacomini \cite{BG15} established the Saint-Venant inequality
$$
\int_\Om w\dd x\leq\int_{B_R}W\dd x
$$
for every $N\geq 2$ and $\beta>0$. They further asked whether the ball maximizes the $L^p$-norm of the Robin torsion function for $1<p\leq\infty$, and, more generally, whether the pointwise comparison $w^\sharp\leq W$ holds in $B_R$; see \cite[Section 4, Open Problem 1]{BG15}.

Alvino, Nitsch, and Trombetti \cite[Theorem~1.1]{ANT23} proved the Lorentz norm comparison
$$
\|u_f\|_{L^{p,1}(\Om)}\leq\|v_{f^\sharp}\|_{L^{p,1}(B_R)}
$$
for $0<p\leq N/(2N-2)$, where $L^{p,1}$ denotes the Lorentz space. They also showed that the pointwise comparison $u_f^\sharp\leq v_{f^\sharp}$ may fail even in dimension two (see \cite[Example~1]{ANT23}). For constant datum, they proved the pointwise comparison $w^\sharp\leq W$ for $N=2$ and Lorentz norm comparisons for $N\geq3$ (see \cite[Theorem~1.3]{ANT23}).

Subsequently, Masiello and Paoli \cite{MP23} studied the rigidity of the planar comparison, while Amato, Barbato, Cito, Masiello, and Paoli \cite[Theorem~1.4]{ABCMP26} established a quantitative estimate in terms of the Fraenkel asymmetry. For the Robin $p$-Laplacian with constant datum, Amato, Gentile, and Masiello \cite[Theorem~1.2]{AGM22} obtained pointwise comparison results for $1<p\leq N/(N-1)$. Related comparison results for mixed boundary conditions, variable Robin parameters, and problems on Riemannian manifolds can be found in \cite{ACNT21,ACNT23,CLW23,CMW23}.

In \cite[Section~5, p.~600]{ANT23}, Alvino, Nitsch, and Trombetti posed the following two questions in dimensions $N\geq3$.

\medskip
\noindent\textbf{Problem 1.} Does $\|u_f\|_{L^1(\Om)}\leq\|v_{f^\sharp}\|_{L^1(B_R)}$ hold for every nonnegative $f\in L^2(\Om)$ and every $\beta>0$?

\medskip
\noindent\textbf{Problem 2.} Does the solution of \eqref{1.2} satisfy $w^\sharp\leq W$ almost everywhere in $B_R$ for every $\beta>0$?

\medskip
We answer both questions in the affirmative. Our main result is the following.

\begin{theorem}\label{thm1}
Let $\Om\subset\R^N$, $N\geq 2$, be a nonempty bounded open set with Lipschitz boundary. Let $w$ and $W$ solve \eqref{1.2} on $\Om$ and $B_R$, respectively, with the same Robin parameter $\beta>0$. Then
\begin{equation}\label{1.4}
w^\sharp(x)\leq W(x)\quad\text{for a.e. }x\in B_R.
\end{equation}
More precisely, if $\Om$ is not a translate of $B_R$, then
\begin{equation}\label{1.5}
w^*(s)<W^*(s)\quad\text{for every }0<s<V,
\end{equation}
where $w^*$ and $W^*$ denote the decreasing rearrangements on $(0,V)$.
\end{theorem}

\begin{remark}\label{rem:lp}
As a consequence of Theorem~\ref{thm1}, for every $1\leq p\leq\infty$,
\begin{equation}\label{eq:lp}
\|w\|_{L^p(\Om)}\leq\|W\|_{L^p(B_R)},
\end{equation}
with equality for any one of these exponents if and only if $\Om$ is a translate of $B_R$. This answers both parts of Open Problem 1 in \cite{BG15}. For $p<\infty$, the equality statement follows directly from \eqref{1.5}. The case $p=\infty$ will be treated in Section~\ref{sect 4}.
\end{remark}

The pointwise comparison for the torsion function also yields an $L^1$ comparison for general nonnegative data. Indeed, by the symmetry of the Robin bilinear form, testing the equations for $u_f$ and $w$ against each other's solutions gives
\[
\int_\Om u_f\dd x=\int_\Om fw\dd x.
\]
The corresponding identity holds on $B_R$. Combining Theorem~\ref{thm1} with the Hardy--Littlewood inequality, we obtain the following result, which answers Problem 1.

\begin{corollary}[A Saint-Venant-type inequality]\label{cor1}
Let $\Om$ and $\beta$ be as in Theorem~\ref{thm1}, and let $f\in L^2(\Om)$ be nonnegative. Then
\begin{equation}\label{1.7}
\|u_f\|_{L^1(\Om)}\leq\|v_{f^\sharp}\|_{L^1(B_R)}.
\end{equation}
If $f=0$ almost everywhere, equality holds for every $\Om$. If $f\not\equiv 0$, equality holds if and only if there exists $x_0\in\R^N$ such that
\begin{equation}\label{1.8}
\Om=B_R(x_0)\quad\text{and}\quad f(x)=f^\sharp(x-x_0)
\quad\text{for a.e. }x\in\Om.
\end{equation}
\end{corollary}

Our approach is based on a reduction of the Robin comparison to a
Dirichlet comparison by means of a supremal convolution. Supremal
convolutions have been used in the study of elliptic equations on convex domains; see Salani \cite{Sal15}. In our setting, the choice of the convolution parameter is dictated by the Robin boundary condition and allows us to exclude boundary contact without assuming the convexity of $\Om$. Another ingredient is a sharp volume estimate for the positivity set of the supremal convolution, obtained by a contact set argument in the spirit of the Alexandrov--Bakelman--Pucci (ABP) method (see \cite{CRS16}). More precisely, Set
\begin{equation}\label{1.9}
b=\frac{R}{N\beta},\qquad Q(x)=\frac{R^2-|x|^2}{2N},\qquad
\theta=\frac{\beta R}{1+\beta R}.
\end{equation}
On the ball, $W-b=Q$ is the Dirichlet torsion function. Extending $Q$ to $\R^N$ by the same quadratic polynomial, we define
\begin{equation}\label{1.10}
U(y)=\sup\bigl\{\theta(w(x)-b)+(1-\theta)Q(z):
 x\in\Om,\ z\in\R^N,\ \theta x+(1-\theta)z=y\bigr\}.
\end{equation}
For $U(y)>0$, the quadratic polynomial associated with \eqref{1.10} has a strictly positive Robin boundary datum. A boundary comparison argument then gives an interior maximizing point.
Setting $D=\{U>0\}$, we establish the following two estimates:
\begin{equation}\label{1.11}
-\Delta U\leq 1\quad\text{in }D,\qquad |D|\leq|\Om|.
\end{equation}
The first estimate follows by translating the maximizing pair in \eqref{1.10} simultaneously. The second is obtained by applying the area formula to the map
$$
x\longmapsto\theta x-N(1-\theta)\nabla w(x)
$$
on the contact set, where its differential is positive semidefinite and has trace $N$. The classical Dirichlet comparison then gives an upper bound for the decreasing rearrangement of $U_+$, whereas the Brunn--Minkowski inequality \cite{Gar02} gives a lower bound in terms of $w^*$ and $Q$. These two estimates coincide when $\Om$ is a ball and lead to the desired comparison.

The paper is organized as follows. In Section~\ref{sec:prelim}, we give a boundary comparison lemma and
recall the level set estimate for a Dirichlet subsolution.
In Section~\ref{sect 3}, we prove \eqref{1.11} and discuss
the equality case in the volume estimate. In Section~\ref{sect 4},
we prove Theorem~\ref{thm1} and Corollary~\ref{cor1}.

\section{Preliminaries}\label{sec:prelim}

\subsection{Rearrangements}
Let $g$ be a nonnegative measurable function with $|\{g>0\}|<\infty$.
For $t\geq0$ and $s>0$, set
\begin{align*}
 \mu_g(t)=|\{g>t\}|
\end{align*}
and
\begin{align*}
 g^*(s)=\inf\{t\geq0:\mu_g(t)\leq s\}.
\end{align*}
In particular, $g^*(s)=0$ for $s\geq|\{g>0\}|$. We use this convention
when comparing functions whose positivity sets have different volumes.
For $g$ defined on $\Om$, its Schwarz rearrangement on $B_R$ is given by
$$g^\sharp(x)=g^*(\omega_N|x|^N)$$ for $0<|x|<R$.

For $s\in(0,V)$, we write $r_s=(s/\omega_N)^{1/N}$. In view of
\eqref{1.3}, we have
\begin{equation}\label{eq:profile}
 W^*(s)=b+Q(r_s)=b+\frac{R^2-r_s^2}{2N},
\end{equation}
where we use the same notation for a radial function and its radial
profile.

\subsection{Boundary comparison}
We write $\dd\sigma$ for integration with respect to
$\mathcal H^{N-1}$ on $\partial\Om$. The weak formulation of \eqref{1.2} is
\begin{equation}\label{2.1}
 \int_\Om\nabla w\cdot\nabla\varphi\dd x+
 \beta\int_{\partial\Om}w\varphi\ds=\int_\Om\varphi\dd x
 \qquad\text{for all }\varphi\in H^1(\Om).
\end{equation}
Here and below boundary integrals are understood in the sense of traces.
Taking $\varphi=1$, we obtain
\begin{equation}\label{2.2}
 \beta\int_{\partial\Om} w\ds=V.
\end{equation}
Testing with $\min\{w,0\}$ gives $w\geq0$. Since $w+|x|^2/(2N)$ is
harmonic in $\Om$, we take the smooth representative of $w$ in $\Om$.
The strong minimum principle gives $w>0$ in $\Om$.

We also record a simple upper bound. Choose $M>0$ such that
$\overline\Om\subset B_M$ and set
\begin{align*}
 \Phi(x)=\frac{M^2-|x|^2}{2N}+\frac{M}{N\beta}.
\end{align*}
Then
\begin{align*}
-\Delta\Phi(x)=1,\quad x\in \Om
\end{align*}
with
$$\partial_\nu\Phi+\beta\Phi\geq -M/N+M/N=0$$ almost everywhere on
$\partial\Om$. Taking $(w-\Phi)_+$ as a test function in the difference
of the two weak formulations gives $w\leq\Phi$. Thus $w$ is bounded.

The next lemma allows us to rule out contact at a boundary point at which the outer normal need not exist. We only use the exterior cone
condition and the weak formulation of the Robin problem.

\begin{lemma}\label{lm2.1}
Let $P$ be a $C^2$ function in a neighborhood of $\overline\Om$.
Suppose that $P\geq w$ in $\Om$ and that for some $\delta>0$,
\begin{equation}\label{2.4}
 \partial_\nu P+\beta P\geq\delta
 \qquad\text{a.e. on }\partial\Om.
\end{equation}
Then, for every $x_0\in\partial\Om$,
\begin{align*}
 \liminf_{\substack{x\to x_0\\x\in\Om}}\big(P(x)-w(x)\big)>0.
\end{align*}
In particular, if $\inf_\Om(P-w)=0$, then $P(x)=w(x)$ for some $x\in\Om$.
\end{lemma}

\begin{proof}
Set $v=P-w$ and $g=\partial_\nu P+\beta P$. By \eqref{2.1},
\begin{equation}\label{2.5}
 \int_\Om\nabla v\cdot\nabla\varphi\dd x+
 \beta\int_{\partial\Om}v\varphi\ds
 =-\int_\Om(1+\Delta P)\varphi\dd x+\int_{\partial\Om}g\varphi\ds
\end{equation}
for every $\varphi\in H^1(\Om)$.

Fix $x_0\in\partial\Om$. By the exterior cone condition, there is a
constant $\kappa>0$ such that for each sufficiently small $\rho>0$ one
can find a point $a_\rho$ satisfying
\begin{equation}\label{2.6}
 |a_\rho-x_0|=\rho,\qquad
 \dist(a_\rho,\overline\Om)\geq\kappa\rho .
\end{equation}
For a constant $A>0$ to be chosen, define
\begin{align*}
 \psi_\rho(x)=A\rho^2\left[
       \left(\frac{\rho}{|x-a_\rho|}\right)^N
       -\left(\frac23\right)^N\right].
\end{align*}
Notice that $\psi_\rho$ is smooth in a neighborhood of $\overline\Om$,
$\psi_\rho(x_0)>0$, and $\psi_\rho\leq0$ outside $B_{3\rho/2}(a_\rho)$.
A direct computation gives
\begin{align*}
 \Delta\psi_\rho(x)=2NA\left(\frac{\rho}{|x-a_\rho|}\right)^{N+2}.
\end{align*}
Choose $A$ so that $$2NA(2/3)^{N+2}\geq1+\|\Delta P\|_{L^\infty(\Om)}.$$
It follows that
\begin{align*}
 \Delta\psi_\rho\geq1+\Delta P
 \quad\text{in }\Om\cap B_{3\rho/2}(a_\rho).
\end{align*}
On the other hand, \eqref{2.6} gives
$|\psi_\rho|\leq C\rho^2$ and $|\nabla\psi_\rho|\leq C\rho$ on
$\overline\Om$, with $C$ independent of $\rho$. Fix $\rho$ so small that
$$\partial_\nu\psi_\rho+\beta\psi_\rho\leq\delta$$ almost everywhere on
$\partial\Om$.

Take $\varphi=(\psi_\rho-v)_+$. Since $v\geq0$, $\varphi$ vanishes
outside $B_{3\rho/2}(a_\rho)$. Integrating by parts for $\psi_\rho$ and
subtracting \eqref{2.5}, we get
\begin{align*}
 \int_\Om|\nabla\varphi|^2\dd x+
       \beta\int_{\partial\Om}\varphi^2\ds
 &=\int_\Om(1+\Delta P-\Delta\psi_\rho)\varphi\dd x\\
 &\quad+\int_{\partial\Om}
    (\partial_\nu\psi_\rho+\beta\psi_\rho-g)\varphi\ds\leq0.
\end{align*}
Since $\beta>0$, we have $\varphi=0$ almost everywhere in $\Om$. By interior continuity,
$v\geq\psi_\rho$ in $\Om$, and hence
\begin{align*}
 \liminf_{\substack{x\to x_0\\x\in\Om}}v(x)\geq
 A\rho^2\big(1-(2/3)^N\big)>0 .
\end{align*}
The last assertion follows by taking a convergent subsequence of a
minimizing sequence for $v$.
\end{proof}

\subsection{Dirichlet comparison}
We recall the following form of Talenti's level set argument
\cite{Tal76}. We give the proof since the open set to which we will
apply the lemma is defined by \eqref{1.10} and its boundary need not
be regular.

\begin{lemma}\label{lm2.2}
Let $u$ be locally Lipschitz in $\R^N$ and suppose that $G=\{u>0\}$ is
bounded. If $-\Delta u\leq1$ in the sense of distributions in $G$, then
\begin{equation}\label{2.7}
 (u_+)^*(s)\leq \frac{1}{2N}
 \left[\left(\frac{|G|}{\omega_N}\right)^{2/N}
       -\left(\frac{s}{\omega_N}\right)^{2/N}\right]_+
 \qquad\text{for }s>0 .
\end{equation}
\end{lemma}

\begin{proof}
Set $m(t)=|\{u>t\}|$ for $t\geq0$. For $t>0$ and $\eps>0$,
the function $\min\{(u-t)_+,\eps\}$ has compact support in $G$.
By mollification, it is an admissible test function. We obtain
\begin{align*}
 \int_{\{t<u<t+\eps\}}|\nabla u|^2\dd x\leq\eps m(t).
\end{align*}
Denote by $\operatorname{Per}(E)$ the perimeter of $E$ in $\R^N$.
By the isoperimetric inequality, the coarea formula, and the
Cauchy--Schwarz inequality,
\begin{align*}
 \eps N\omega_N^{1/N}m(t+\eps)^{1-1/N}
 &\leq\int_t^{t+\eps}\operatorname{Per}(\{u>\tau\})\dd\tau\\
 &=\int_{\{t<u<t+\eps\}}|\nabla u|\dd x\\
 &\leq\big[\eps m(t)\big(m(t)-m(t+\eps)\big)\big]^{1/2}.
\end{align*}
Squaring both sides, dividing by $\eps^2$, and letting $\eps\downarrow0$,
we have, for almost every $t>0$ with $m(t)>0$,
\begin{align*}
 -m'(t)\geq N^2\omega_N^{2/N}m(t)^{1-2/N}.
\end{align*}
Consequently,
\begin{align*}
 -\frac{\mathrm d}{\mathrm dt}
 \left(\frac{m(t)}{\omega_N}\right)^{2/N}\geq2N .
\end{align*}
Since $m$ is nonincreasing, for $t>0$ with $m(t)>0$, we have
\begin{align*}
 \left(\frac{|G|}{\omega_N}\right)^{2/N}
 -\left(\frac{m(t)}{\omega_N}\right)^{2/N}
 &\geq -\int_0^t\frac{\mathrm d}{\mathrm d\tau}
 \left(\frac{m(\tau)}{\omega_N}\right)^{2/N}\dd\tau\\
 &\geq 2Nt.
\end{align*}
Thus
\begin{equation}\label{eq:radius}
 \left(\frac{m(t)}{\omega_N}\right)^{2/N}
 \leq\left(\frac{|G|}{\omega_N}\right)^{2/N}-2Nt .
\end{equation}
For $0<t<(u_+)^*(s)$, we have $m(t)>s$. Substituting this in
\eqref{eq:radius} and letting $t\uparrow(u_+)^*(s)$ proves
\eqref{2.7} when $(u_+)^*(s)>0$. The other case is immediate.
\end{proof}

\section{The supremal convolution}\label{sect 3}

We now prove the two estimates in \eqref{1.11}. Recall that
\begin{align*}
 Q(z)=\frac{R^2-|z|^2}{2N},\qquad b=\frac{R}{N\beta},\qquad
 \frac{\theta}{1-\theta}=\beta R .
\end{align*}
Let $U$ be given by \eqref{1.10} and set $D=\{y\in\R^N:U(y)>0\}$.
We allow $z$ to range over the whole space, including the region where
$Q$ is negative. For a fixed $y$, the only restriction on $x$ in
\eqref{1.10} is then $x\in\Om$.

To see how the construction works on a ball, suppose that $\Om=B_R$.
Then $w-b=Q$ on $B_R$. If $y=\theta x+(1-\theta)z$, then
\begin{equation}\label{1.9uadratic}
 \theta Q(x)+(1-\theta)Q(z)
 =Q(y)-\frac{\theta(1-\theta)}{2N}|x-z|^2.
\end{equation}
Thus $U\leq Q$ on $\R^N$ and equality holds on $B_R$ by taking $x=z=y$.
In particular, $D=B_R$. For general $\Om$, we will show that $U$ is a
subsolution of the Dirichlet torsion problem in $D$ and that $|D|\leq V$.

\subsection{Interior contact}
We first show that the supremum in \eqref{1.10} is attained at an interior point of $\Om$ whenever $U(y)>0$.

For fixed $y\in\R^N$, put
\begin{align*}
 z_y(x)=\frac{y-\theta x}{1-\theta}
       =(1+\beta R)y-\beta R x .
\end{align*}
Eliminating $z$ in \eqref{1.10}, we obtain
\begin{equation}\label{eq:sup}
 U(y)=\sup_{x\in\Om}
 \left\{\theta(w(x)-b)+(1-\theta)Q\big(z_y(x)\big)\right\}.
\end{equation}
Since $\Om$ and $w$ are bounded, $U$ is finite and $U(y)\to-\infty$ as
$|y|\to\infty$. Moreover, on each bounded set of $y$'s, the functions
in the supremum have a common Lipschitz constant. Consequently, $U$ is
locally Lipschitz and $D$ is a bounded open set.

\begin{lemma}\label{lm3.1}
For every $y\in D$, the supremum in \eqref{eq:sup} is attained at some
$x\in\Om$. At each such point,
\begin{equation}\label{eq:contact}
 z_y(x)=-N\nabla w(x),\qquad
 D^2w(x)\leq\frac{\beta R}{N}I .
\end{equation}
\end{lemma}

\begin{proof}
Fix $y\in D$ and consider the polynomial
\begin{align}
 P_y(x)
 &=b+\frac{U(y)}{\theta}
       -\frac{1-\theta}{\theta}Q\big(z_y(x)\big)\notag\\
 &=\frac b2+\frac{U(y)}{\theta}
       +\frac{|z_y(x)|^2}{2N\beta R}.\label{eq:Py}
\end{align}
By \eqref{eq:sup}, $P_y\geq w$ in $\Om$ and
$\inf_\Om(P_y-w)=0$. A direct computation gives
\begin{align*}
 \nabla P_y(x)=-\frac{z_y(x)}{N},\qquad
 D^2P_y(x)=\frac{\beta R}{N}I.
\end{align*}
Hence, for almost every $x\in\partial\Om$, we have
\begin{align}
 \partial_\nu P_y+\beta P_y
 &=-\frac{z_y(x)\cdot\nu}{N}+\frac{R}{2N}
    +\frac{\beta U(y)}{\theta}+\frac{|z_y(x)|^2}{2NR}\notag\\
 &=\frac{\beta U(y)}{\theta}
       +\frac{|z_y(x)-R\nu|^2}{2NR}.\label{eq:square}
\end{align}
In particular, \eqref{2.4} holds with
$\delta=\beta U(y)/\theta>0$. Lemma~\ref{lm2.1} gives a point
$x\in\Om$ at which $P_y(x)=w(x)$. This is precisely a maximizing point in
\eqref{eq:sup}. At any such point,
\begin{align*}
 \nabla w(x)=\nabla P_y(x),\qquad D^2w(x)\leq D^2P_y(x).
\end{align*}
This proves \eqref{eq:contact}.
\end{proof}

\begin{remark}\label{rem:theta}
The identity \eqref{eq:square} explains the choice of $\theta$.
Indeed, if $\theta/(1-\theta)=k>0$ in \eqref{1.10}, then the part of
$\partial_\nu P_y+\beta P_y$ independent of $U(y)$ is
\begin{align*}
 \frac RN-\frac{\beta R^2}{2Nk}
   -\frac{z_y\cdot\nu}{N}+\frac{\beta|z_y|^2}{2Nk}.
\end{align*}
Its minimum over $z_y\in\R^N$ equals
$-(k-\beta R)^2/(2N\beta k)$. Thus $k=\beta R$ is the unique choice
for which this expression is nonnegative for all $z_y$.
\end{remark}

\subsection{Differential inequality}

\begin{lemma}\label{lm3.3}
The function $U$ satisfies $-\Delta U\leq1$ in $D$ in the sense of
distributions.
\end{lemma}

\begin{proof}
Let $y\in D$ and take a maximizing pair $(x,z)$ in \eqref{1.10}, which
exists by Lemma~\ref{lm3.1}. For $|\xi|<\dist(x,\partial\Om)$,
the pair $(x+\xi,z+\xi)$ is admissible for $y+\xi$. Hence
\begin{align*}
 U(y+\xi)\geq\theta\big(w(x+\xi)-b\big)+(1-\theta)Q(z+\xi).
\end{align*}
Since the functions $w(x)+|x|^2/(2N)$ and $Q(z)+|z|^2/(2N)$ are
harmonic in $\Om$ and $\R^N$, respectively, for
$0<\rho<\min\{\dist(x,\partial\Om),\dist(y,\partial D)\}$ we have
\begin{align*}
 \frac{1}{|\partial B_\rho|}\int_{\partial B_\rho}w(x+\xi)\dd\sigma(\xi)
 =w(x)-\frac{\rho^2}{2N},
\end{align*}
and
\begin{align*}
 \frac{1}{|\partial B_\rho|}\int_{\partial B_\rho}Q(z+\xi)\dd\sigma(\xi)
 =Q(z)-\frac{\rho^2}{2N}.
\end{align*}
It follows that
\begin{align*}
 \frac{1}{|\partial B_\rho|}\int_{\partial B_\rho}U(y+\xi)\dd\sigma(\xi)
 &\geq\theta\left(w(x)-b-\frac{\rho^2}{2N}\right)\\
 &\quad +(1-\theta)\left(Q(z)-\frac{\rho^2}{2N}\right)\\
 &=U(y)-\frac{\rho^2}{2N}.
\end{align*}
Consequently,
\begin{align*}
 \frac{1}{|\partial B_\rho|}\int_{\partial B_\rho}
 \left(U(y+\xi)+\frac{|y+\xi|^2}{2N}\right)\dd\sigma(\xi)
 \geq U(y)+\frac{|y|^2}{2N}.
\end{align*}
Thus $U(y)+|y|^2/(2N)$ is subharmonic in $D$, which implies that
$-\Delta U\leq1$ in $D$ in the sense of distributions.
\end{proof}

\subsection{Volume estimate}
We now estimate the volume of $D$ by applying the area formula on the
contact set, in the spirit of \cite[Section~3]{CRS16}.

\begin{proposition}\label{prop3.4}
Let $D=\{U>0\}$. Then
\begin{equation}\label{eq:volume}
 |D|\leq|\Om|.
\end{equation}
Equality holds if and only if $\Om$ is a translate of $B_R$.
\end{proposition}

\begin{proof}
Define $T:\Om\to\R^N$ by
\begin{align*}
 T(x)=\theta x-N(1-\theta)\nabla w(x)
\end{align*}
and let
\begin{align*}
 C=\big\{x\in\Om:
 U(T(x))=\theta(w(x)-b)+(1-\theta)Q(-N\nabla w(x))>0\big\}.
\end{align*}
The set $C$ is Borel. For every $y\in D$, Lemma~\ref{lm3.1} gives
a maximizing pair $(x,z)$ with $z=-N\nabla w(x)$. It follows that
$y=T(x)$ and $x\in C$. Conversely, if $x\in C$, then $T(x)\in D$ and
$x$ is a maximizing point for $U(T(x))$. Therefore
\begin{equation}\label{eq:image}
 T(C)=D .
\end{equation}

For $x\in C$, \eqref{eq:contact} and $\theta=\beta R(1-\theta)$ imply
\begin{align*}
 DT(x)=\theta I-N(1-\theta)D^2w(x)\geq0.
\end{align*}
On the other hand, since $-\Delta w=1$,
\begin{align*}
 \tr DT=N\theta-N(1-\theta)\Delta w=N .
\end{align*}
The arithmetic-geometric mean inequality applied to the eigenvalues
of $DT$ gives
\begin{equation}\label{eq:jac}
 0\leq\det DT\leq\left(\frac{\tr DT}{N}\right)^N=1
 \qquad\text{on }C.
\end{equation}
Since $T$ is smooth in $\Om$, applying the area formula
\cite[Chapter~3]{EG15} on an exhaustion of $\Om$ by relatively compact
open sets gives
\begin{align*}
 \int_C\det DT(x)\dd x=\int_D\mathcal{N}(T,C,y)\dd y,
\end{align*}
where $\mathcal{N}(T,C,y)$ denotes the number of preimages of $y$ in $C$.
By \eqref{eq:image}, $\mathcal{N}(T,C,y)\geq1$ for every $y\in D$.
Consequently, by \eqref{eq:jac},
\begin{equation}\label{eq:area}
 |D|=|T(C)|\leq\int_C\det DT\dd x\leq |C|\leq|\Om|.
\end{equation}

Suppose now that $|D|=|\Om|$. Equality holds throughout \eqref{eq:area}.
Thus $C$ has full measure in $\Om$, and $\det DT=1$ almost everywhere
on $C$. Equality in \eqref{eq:jac} implies $DT=I$ almost everywhere
in $\Om$. By interior smoothness,
\begin{equation}\label{eq:hessian}
 D^2 w=-\frac1N I\qquad\text{in }\Om.
\end{equation}
Moreover, for $x\in C$, \eqref{eq:Py} with $y=T(x)$ gives
\begin{align*}
 w(x)=\frac b2+\frac{U(T(x))}{\theta}
             +\frac{N|\nabla w(x)|^2}{2\beta R}.
\end{align*}
Since $U(T(x))>0$ on $C$, we obtain by continuity
\begin{equation}\label{eq:lower}
 \beta w\geq\frac{R}{2N}+\frac{N|\nabla w|^2}{2R}
 \qquad\text{in }\Om .
\end{equation}

By \eqref{eq:hessian}, on each connected component of $\Om$ there exist
$a\in\R$ and $p\in\R^N$ such that $w(x)=a-|x-p|^2/(2N)$.
Every boundary point has a Lipschitz graph neighborhood in which the
portion of $\Om$ belongs to a single component. Thus the polynomial
expression extends to that boundary patch. Using test functions
supported in the neighborhood in \eqref{2.1} and integrating by
parts, we have $\beta w=-\nabla w\cdot\nu$ almost everywhere on the
patch. Taking boundary values in \eqref{eq:lower}, we get
\begin{align*}
 |\nabla w|\geq\beta w\geq
 \frac{R}{2N}+\frac{N|\nabla w|^2}{2R}
 =|\nabla w|+\frac{N}{2R}\left(|\nabla w|-\frac RN\right)^2 .
\end{align*}
It follows that $|\nabla w|=\beta w=R/N$ almost everywhere on $\partial\Om$.
By \eqref{2.2},
\begin{align*}
 \operatorname{Per}(\Om)=\frac{NV}{R}
 =N\omega_N^{1/N}V^{(N-1)/N}.
\end{align*}
By the equality case of the isoperimetric inequality, there exists
$p\in\R^N$ such that $|\Om\triangle B_R(p)|=0$. Since both sets are open,
their closures coincide. As $\Om$ has Lipschitz boundary, we have
\begin{align*}
 \Om=\operatorname{int}\overline\Om
 =\operatorname{int}\overline{B_R(p)}=B_R(p).
\end{align*}

Conversely, if $\Om=B_R(p)$, then $w(x)-b=Q(x-p)$.
Applying \eqref{1.9uadratic} to $x-p$ and $z$ gives
$U(y)\leq Q(y-\theta p)$, with equality when $|y-\theta p|<R$.
Thus $D=B_R(\theta p)$, as desired.
\end{proof}

\section{Proofs of the main results}\label{sect 4}
In this section, we prove Theorem \ref{thm1}.
\subsection{Proof of Theorem~\ref{thm1}}
Set
\begin{align*}
 S=\left(\frac{|D|}{\omega_N}\right)^{1/N}.
\end{align*}
By Proposition~\ref{prop3.4}, $S\leq R$. In view of
Lemma~\ref{lm3.3}, we can apply Lemma~\ref{lm2.2} to
$U$. To obtain a comparison for $w$, we also need a lower bound for the
decreasing rearrangement of $U_+$. The following lemma gives both bounds.

\begin{lemma}\label{lm4.1}
For every $0<s<V$, we have
\begin{equation}\label{eq:both}
 \theta\big(w^*(s)-b\big)+(1-\theta)\frac{R^2-r_s^2}{2N}
 \leq (U_+)^*(s)\leq\frac{(S^2-r_s^2)_+}{2N}.
\end{equation}
\end{lemma}

\begin{proof}
The second inequality follows from Lemmas~\ref{lm2.2}
and~\ref{lm3.3}. To prove the first one, fix $0<s<V$ and take
$0<t<w^*(s)$. Since $w>0$ in $\Om$, we have $w^*(s)>0$.
Let $E_t=\{x\in\Om:w(x)>t\}$. By the definition of $w^*$,
\begin{align*}
 |E_t|>s=|B_{r_s}|.
\end{align*}
For $x\in E_t$ and $z\in B_{r_s}$, it follows from \eqref{1.10} that
\begin{align*}
 U\big(\theta x+(1-\theta)z\big)>
 \theta(t-b)+(1-\theta)Q(r_s).
\end{align*}
Consequently, setting $\tau=\theta(t-b)+(1-\theta)Q(r_s)$, we have
\begin{equation}\label{eq:inclusion}
 \theta E_t+(1-\theta)B_{r_s}\subseteq\{U>\tau\}.
\end{equation}
By the Brunn--Minkowski inequality \cite{Gar02},
\begin{align*}
 |\theta E_t+(1-\theta)B_{r_s}|^{1/N}
 &\geq\theta|E_t|^{1/N}+(1-\theta)|B_{r_s}|^{1/N}\\
 &>s^{1/N}.
\end{align*}
If $\tau>0$, then $|\{U_+>\tau\}|>s$, and hence $(U_+)^*(s)\geq\tau$.
This last inequality is automatic if $\tau\leq0$. Letting
$t\uparrow w^*(s)$ proves the first inequality in \eqref{eq:both}.
\end{proof}

\begin{proof}[Proof of Theorem~\ref{thm1}]
By Lemma~\ref{lm4.1} and \eqref{eq:profile}, subtracting
$Q(r_s)$ from the first and last terms of \eqref{eq:both} gives
\begin{align*}
 \theta\big(w^*(s)-W^*(s)\big)
 &\leq\frac{(S^2-r_s^2)_+-(R^2-r_s^2)}{2N}\\
 &=-\frac{1}{2N}\min\{R^2-S^2,R^2-r_s^2\}.
\end{align*}
Thus for every $0<s<V$,
\begin{equation}\label{eq:deficit}
 W^*(s)-w^*(s)\geq
 \frac{1}{2N\theta}\min\{R^2-S^2,R^2-r_s^2\}.
\end{equation}
Since $S\leq R$, this gives \eqref{1.4}. If $\Om$ is not a translate
of $B_R$, then $S<R$ by Proposition~\ref{prop3.4}. As $r_s<R$, the
right-hand side of \eqref{eq:deficit} is strictly positive, which proves
\eqref{1.5}. Conversely, on a translate of $B_R$ the two decreasing
rearrangements agree by \eqref{1.3}.
\end{proof}

For completeness, we verify the assertion in Remark~\ref{rem:lp}.
For $1\leq p<\infty$, equimeasurability gives
\begin{align*}
 \int_\Om w^p\dd x=\int_0^V w^*(s)^p\dd s
 \leq\int_0^V W^*(s)^p\dd s=\int_{B_R} W^p\dd x .
\end{align*}
The inequality is strict for a nonball by \eqref{1.5}. For
$p=\infty$, letting $s\downarrow0$ in \eqref{eq:deficit}, we obtain
\begin{align*}
 \|W\|_{L^\infty(B_R)}-\|w\|_{L^\infty(\Om)}
 \geq\frac{R^2-S^2}{2N\theta}.
\end{align*}
Proposition~\ref{prop3.4} gives the desired equality case.

\subsection{Proof of Corollary~\ref{cor1}}
The strict inequality in \eqref{1.5} will be used here since
$f^\sharp$ may vanish on a set of positive measure.

\begin{proof}[Proof of Corollary~\ref{cor1}]
Taking $u_f$ as a test function in \eqref{2.1} and $w$ as a test
function in the weak formulation of \eqref{1.1}, we obtain
\begin{align*}
 \int_\Om u_f\dd x
 =\int_\Om\nabla w\cdot\nabla u_f\dd x
    +\beta\int_{\partial\Om}wu_f\ds
 =\int_\Om fw\dd x.
\end{align*}
Similarly, $\int_{B_R}\ush\dd x=\int_{B_R}\fsh W\dd x$.
Since $f$ and $\fsh$ are nonnegative, testing with the negative parts
gives $u_f\geq0$ and $\ush\geq0$. By the Hardy--Littlewood inequality
and Theorem~\ref{thm1},
\begin{align}
 \|u_f\|_{L^1(\Om)}
 &=\int_\Om fw\dd x
 \leq\int_{B_R}\fsh\ws\dd x\notag\\
 &\leq\int_{B_R}\fsh W\dd x
 =\|\ush\|_{L^1(B_R)}.\label{eq:chain}
\end{align}
If $f=0$ almost everywhere, equality holds for every $\Om$. Assume that
$f\not\equiv0$. Then $\fsh>0$ on a set of positive measure. If $\Om$ is
not a translate of $B_R$, \eqref{1.5} makes the second inequality
in \eqref{eq:chain} strict.

It remains to consider $\Om=B_R(x_0)$. Set $g(x)=f(x+x_0)$ on $B_R$.
Since $w(x+x_0)=W(x)$, equality in \eqref{eq:chain} is equivalent to
\begin{equation}\label{eq:HL}
 \int_{B_R}gW\dd x=\int_{B_R}\fsh W\dd x .
\end{equation}
For $t>0$, let $A_t=\{g>t\}$ and $F_t=\{\fsh>t\}$. Up to a null set,
$F_t$ is the centered ball of radius $\rho_t=(|A_t|/\omega_N)^{1/N}$.
We use the convention $B_0=\varnothing$. Since $|A_t|=|F_t|$,
subtracting $W(\rho_t)$ in the two integrals and using \eqref{1.3}
yields
\begin{align}
 \int_{F_t}W\dd x-\int_{A_t}W\dd x
 &=\int_{F_t\setminus A_t}\big(W(x)-W(\rho_t)\big)\dd x\notag\\
 &\quad+\int_{A_t\setminus F_t}\big(W(\rho_t)-W(x)\big)\dd x\notag\\
 &=\frac{1}{2N}\int_{A_t\triangle F_t}
 \big||x|^2-\rho_t^2\big|\dd x\geq0.\label{eq:sets}
\end{align}
The right-hand side vanishes precisely when $|A_t\triangle F_t|=0$.
By the layer-cake formula, \eqref{eq:HL} forces equality in
\eqref{eq:sets} for almost every $t>0$. Hence
\begin{align*}
 \int_{B_R}|g-\fsh|\dd x
 =\int_0^\infty |A_t\triangle F_t|\dd t=0 .
\end{align*}
This proves \eqref{1.8}. The converse follows from translation
invariance and uniqueness of the weak solution.
\end{proof}

\medskip
\noindent\textbf{AI disclosure.}
 The authors used OpenAI's ChatGPT as an assistive tool in the development of the paper. The authors take full responsibility for all mathematical arguments.

\bibliographystyle{alpha}
\bibliography{ref}

\end{document}